\documentclass[11pt]{article}
\usepackage[margin=1in]{geometry}
\usepackage{amsmath,amssymb,amsthm,booktabs,array,hyperref}
\hypersetup{pdfauthor={Vitaly I. Voloshin},colorlinks=true,linkcolor=black,citecolor=black,urlcolor=blue}
\newtheorem{theorem}{Theorem}\newtheorem{lemma}{Lemma}\newtheorem{corollary}{Corollary}
\newcommand{\STS}{\mathrm{STS}}\newcommand{\CSTS}{\mathrm{CSTS}}\newcommand{\BSTS}{\mathrm{BSTS}}
\newcommand{\uc}{\overline{\chi}}
\title{Almost All Bi-Steiner Triple Systems Are Uncolorable}
\author{Vitaly I. Voloshin\\\normalsize Troy University}\date{December 2026}
\begin{document}\maketitle\vspace{-1.5em}
\begin{abstract}
We survey the coloring properties of Steiner triple systems whose blocks are interpreted as D-edges, C-edges or bi-edges of a mixed hypergraph. The first two classes are always colorable, whereas the third contains uncolorable systems. We prove that the proportion of colorable bi-Steiner triple systems of admissible order $v$ is at most $\exp(-cv^2)$ for some absolute constant $c>0$, both in the labeled and nonisomorphic settings. The proof combines a necessary condition on color-class sizes, an entropy bound for systems with a prescribed independent set, and Keevash's asymptotic enumeration theorem. This establishes the assertion posed as an open problem by Tuza and Voloshin.
\end{abstract}
\section{Introduction}
A Steiner triple system of order $v$, denoted by $\STS(v)$, is a pair $(X,\mathcal B)$, where $|X|=v$ and $\mathcal B$ is a family of triples such that every pair of distinct vertices is contained in exactly one block. Such a system exists if and only if $v\equiv1,3\pmod6$. It has $v(v-1)/6$ blocks and each vertex belongs to $(v-1)/2$ blocks. We consider $v\ge3$ throughout.

A mixed hypergraph is a triple $(X,\mathcal C,\mathcal D)$, where every C-edge must contain two vertices of the same color and every D-edge must contain two vertices of different colors in a proper coloring \cite{voloshin}. A bi-edge belongs to both families. A strict $k$-coloring uses exactly $k$ colors. The lower and upper chromatic numbers $\chi$ and $\uc$ are the smallest and largest feasible numbers of colors, respectively, when the system is colorable.

Every Steiner triple system gives rise to three natural mixed hypergraphs, as shown in Table~\ref{types}.
\begin{table}[h]\centering\caption{The three coloring models.}\label{types}
\begin{tabular}{lll}\toprule System & Mixed hypergraph & Colors in each block\\\midrule
STS & $(X,\varnothing,\mathcal B)$ & 2 or 3\\
CSTS & $(X,\mathcal B,\varnothing)$ & 1 or 2\\
BSTS & $(X,\mathcal B,\mathcal B)$ & Exactly 2\\\bottomrule\end{tabular}\end{table}
\section{Survey of coloring properties}
\subsection{Steiner triple systems}
For STS, assigning different colors to all vertices gives $\uc=v$. Splitting a color class preserves proper coloring, so the feasible set is the interval $[\chi,v]\cap\mathbb Z$. The lower chromatic number is at least 3 for $v\ge7$ and is unbounded over all systems. Haddad \cite{haddad} established the existence of 4-chromatic systems at every admissible order $v\ge21$. The exhaustive study of STS(19) established that all systems of that order are 3-chromatic \cite{kaski}.
\subsection{C-Steiner triple systems}
For CSTS, the monochromatic coloring is proper, hence $\chi=1$. Merging color classes preserves proper coloring; the feasible set is therefore $[1,\uc]\cap\mathbb Z$. Milazzo and Tuza \cite{mt,mt2} established the sharp universal bound
\begin{equation}\uc(\CSTS(v))\le\lfloor\log_2(v+1)\rfloor.\label{logbound}\end{equation}
For $v\ge7$, a strict 3-coloring always exists: fix a vertex $x$ and give it a unique color. The blocks containing $x$ partition the other vertices into pairs. Partition these pairs into two nonempty groups and give each group its own color. Every block through $x$ then has a monochromatic pair, and every other block uses at most two colors. Thus $\uc\ge3$ for $v\ge7$. Equality in (\ref{logbound}) occurs for binary projective systems of order $2^h-1$.
\subsection{Bi-Steiner triple systems}
In BSTS, each block contains exactly two colors. This condition is also known as bicoloring \cite{cdr}. The smallest uncolorable systems have order 15; of the 80 nonisomorphic systems, 23 are colorable and 57 are not \cite{survey,tuza,bst15}. Uncolorable examples exist at every admissible order $v\ge15$ \cite{tuza}. In the colorable case, for $v\ge7$,
\[3\le\chi(\BSTS(v))\le\uc(\BSTS(v))\le\lfloor\log_2(v+1)\rfloor.\]
The asymptotic prevalence of uncolorability was posed explicitly in \cite{tuza}. The following sections establish that property quantitatively.
\subsection{Numerical values}
Tables~\ref{classical}--\ref{counts} summarize selected orders in the spirit of the tables in \cite{voloshin,survey}. Exact values, existence results and universal bounds are distinguished. In particular, the enumeration of STS(21) is due to Heinlein and collaborators \cite{heinlein}; it is a count, not a complete classification of chromatic numbers.
\begin{table}[ht]\centering\caption{Classical chromatic numbers and enumeration of STS.}\label{classical}
\begin{tabular}{rrcc}\toprule
$v$ & Nonisomorphic systems & $\chi$ (known values) & $\uc$\\\midrule
3&1&2&3\\7&1&3&7\\9&1&3&9\\13&2&3&13\\15&80&3&15\\19&11,084,874,829&3&19\\21&14,796,207,517,873,771&3,4$^*$&21\\25&--&4$^*$&25\\27&--&4$^*$&27\\31&--&4$^*$&31\\33&--&4$^*$&33\\39&--&4$^*$&39\\63&--&4$^*$&63\\\bottomrule
\end{tabular}\\[3pt]\small $^*$Attained values; not asserted to be exhaustive. A dash indicates no count given.
\end{table}
\begin{table}[ht]\centering\caption{CSTS chromatic parameters and the order-wise BSTS spectrum.}\label{cvalues}
\begin{tabular}{rccc}\toprule
$v$ & $\chi(\CSTS)$ & Bounds for $\uc(\CSTS)$ & BSTS strict color counts$^*$\\\midrule
3&1&2&2\\7&1&3&3\\9&1&3&3\\13&1&3&3\\15&1&3--4&4\\19&1&3--4&3,4\\21&1&3--4&3\\25&1&3--4&3,4\\27&1&3--4&3,4\\31&1&3--5&3,5\\33&1&3--5&4\\37&1&3--5&--\\39&1&3--5&--\\63&1&3--6&6$^\dagger$\\127&1&3--7&7$^\dagger$\\255&1&3--8&8$^\dagger$\\511&1&3--9&9$^\dagger$\\1023&1&3--10&10$^\dagger$\\\bottomrule
\end{tabular}\\[3pt]\small\parbox{0.93\linewidth}{$^*$Values for orders 7--33 are reported in \cite{cdr}; the spectrum is taken across systems of a given order, not for a single system. $^\dagger$Attained by a binary projective system, not asserted exhaustive. Bounds in the CSTS column need not be exact extrema.}
\end{table}
\begin{table}[ht]\centering\caption{Colorability of small BSTS (nonisomorphic systems).}\label{counts}
\begin{tabular}{rrrrr}\toprule
$v$ & Total & Colorable & Uncolorable & Uncolorable (\%)\\\midrule
3&1&1&0&0\\7&1&1&0&0\\9&1&1&0&0\\13&2&2&0&0\\15&80&23&57&71.25\\19&11,084,874,829&--&--&--\\21&14,796,207,517,873,771&--&--&--\\\bottomrule
\end{tabular}\\[3pt]\small Dashes indicate that complete colorability counts are not supplied.
\end{table}
\clearpage
\section{A necessary condition for colorability}
\begin{lemma}If a BSTS of order $v$ has a strict $k$-coloring with color-class sizes $n_1,\ldots,n_k$, then
\[\sum_{i=1}^k n_i^2=\frac{v(v+2)}3.\]
\end{lemma}
\begin{proof} Each block contains exactly one monochromatic pair, and each pair belongs to exactly one block. Consequently,
\[\sum_{i=1}^k\binom{n_i}{2}=\frac{v(v-1)}6.\]
Using $\sum_i n_i=v$ gives the identity.
\end{proof}
\begin{lemma} Every colorable BSTS of order $v$ has a color class of cardinality at least $\lceil(v+2)/3\rceil$.\end{lemma}
\begin{proof} If $M=\max_i n_i$, then $v(v+2)/3=\sum_i n_i^2\le M\sum_i n_i=Mv$.\end{proof}
Write $\alpha_D(H)$ for the largest cardinality of a subset of vertices containing no D-edge. Each color class is D-independent, so the preceding lemmas give
\begin{equation}\alpha_D(\BSTS(v))\ge\left\lceil\frac{v+2}{3}\right\rceil\quad\text{if the system is colorable.}\label{necessary}\end{equation}
\section{An entropy estimate}
Let $N(v)$ denote the number of labeled STS on a fixed $v$-element set $X$, and $N(v;A)$ the number in which a fixed subset $A\subset X$ is independent. All logarithms in this section are natural. Limits are along admissible orders.
\begin{lemma}\label{entropy} Fix $0<\varepsilon<1$ and let $|A|=\lceil\varepsilon v\rceil$. Then
\[\frac{N(v;A)}{N(v)}\le\exp\left[-\left(\frac{\varepsilon^2}{6}\log\frac1{1-\varepsilon}+o(1)\right)v^2\right].\]
\end{lemma}
\begin{proof} If the family is empty, the assertion is immediate. Otherwise choose a system uniformly from this family. For each pair $p\in\binom X2$, let $Z_p$ be the third vertex of its unique block. The vector $(Z_p)_p$ determines the system. Let $a=|A|$, and let $d_p$ denote the number of third vertices allowed by the restriction on $A$. Thus
\[d_p=\begin{cases}v-a,&p\subset A,\\v-2,&\text{otherwise}.\end{cases}\]
We adapt the entropy argument of Linial and Luria \cite{ll}. Independently of the system, assign each pair an independent uniform label in $[0,1]$, and reveal the variables $Z_p$ in decreasing label order. Fix a pair $p=\{x,y\}$ and condition on its label being $t$ and on the actual system. If either of the other two pairs of its block $\{x,y,z\}$ has already been revealed, then $Z_p$ is determined. The complementary event has probability $t^2$.

On this event, an alternative allowed vertex $w\ne z$ can remain feasible only if neither of the two actual blocks containing $\{x,w\}$ and $\{y,w\}$ has been revealed. Indeed, a revelation of any pair of such a block fixes all its pairs, ruling out the proposed block $\{x,y,w\}$. These two blocks are distinct from each other and from $\{x,y,z\}$. Their six pairs are distinct, and the probability that all six labels are below $t$, conditional on the complementary event above, is $t^6$.

The true vertex $z$ is always feasible. Thus the conditional expected number of feasible choices on the event of probability $t^2$ is at most $1+(d_p-1)t^6$. The entropy chain rule, the bound of entropy by the logarithm of support size, and Jensen's inequality give
\begin{equation}\log N(v;A)\le\sum_{p\in\binom X2}\int_0^1t^2\log(1+(d_p-1)t^6)\,dt.\label{int}\end{equation}
Here the support size is determined by the previously revealed variables and the reveal order; the estimates conditional on the actual system can be averaged over that system. No independence of the alternative choices is needed.

For $d\to\infty$, dominated convergence yields
\[\int_0^1t^2\log(1+(d-1)t^6)\,dt=\frac13\log d-\frac23+o(1).\]
Indeed, after subtracting $\log d$ inside the logarithm, the integrand lies between $6t^2\log t$ and zero, and converges to the former. Since $\int_0^1 t^2\log t\,dt=-1/9$, the formula follows. Both possible values of $d_p$ grow linearly with $v$, so (\ref{int}) implies
\begin{align*}
\log N(v;A)&\le\frac13\binom v2(\log v-2)
 +\frac13\binom a2\log(1-a/v)+o(v^2).
\end{align*}
By the asymptotic enumeration theorem of Keevash \cite{keevash},
\begin{equation}\log N(v)=\frac{v^2}{6}(\log v-2)+o(v^2).\label{enum}\end{equation}
Subtracting (\ref{enum}) and using $a=\varepsilon v+O(1)$ proves the result.
\end{proof}
\section{Almost all BSTS are uncolorable}
Let $N_B(v)$ denote the number of labeled systems that are colorable as BSTS.
\begin{theorem}\label{main} As $v\to\infty$ through admissible orders,
\[\boxed{\frac{N_B(v)}{N(v)}\le\exp\left[-\left(\frac{\log(3/2)}{54}+o(1)\right)v^2\right].}\]
In particular, almost all BSTS are uncolorable.
\end{theorem}
\begin{proof} By (\ref{necessary}), every colorable system has an independent subset of size $a=\lceil v/3\rceil$. All fixed subsets of this size have the same count $N(v;A)$ by relabeling. The union bound and Lemma~\ref{entropy} with $\varepsilon=1/3$ imply
\begin{align*}
\frac{N_B(v)}{N(v)}&\le\binom va\frac{N(v;A)}{N(v)}\\
&\le 2^v\exp\left[-\left(\frac{\log(3/2)}{54}+o(1)\right)v^2\right]\\
&=\exp\left[-\left(\frac{\log(3/2)}{54}+o(1)\right)v^2\right].
\end{align*}
The positive constant $\log(3/2)/54=0.0075086\ldots$ completes the proof.
\end{proof}
\begin{corollary} Almost all nonisomorphic BSTS are uncolorable, with the same exponential upper bound on the proportion of colorable systems.\end{corollary}
\begin{proof} If $U(v)$ and $U_B(v)$ count all and colorable isomorphism classes, respectively, then $U(v)\ge N(v)/v!$ and $U_B(v)\le N_B(v)$. Hence $U_B(v)/U(v)\le v!N_B(v)/N(v)$; the factor $v!=\exp(o(v^2))$ does not affect the exponent in Theorem~\ref{main}.\end{proof}
\begin{corollary} For every fixed $\varepsilon>0$, almost all STS satisfy $\alpha_D<\varepsilon v$. In particular, the independence ratio converges to zero in probability and the lower chromatic number tends to infinity in probability.\end{corollary}
\begin{proof} For $0<\varepsilon<1$, apply Lemma~\ref{entropy} and the union bound over at most $2^v$ subsets. The chromatic number assertion follows from $\chi\ge v/\alpha_D$. The case $\varepsilon\ge1$ follows from any smaller positive value.\end{proof}
\begin{corollary} Almost all BSTS have identically zero chromatic polynomial and zero chromatic spectrum.\end{corollary}
\section{Concluding remarks}
Although colorable BSTS are asymptotically negligible, they exist in arbitrarily large orders. On the nonzero vectors of $\mathbb F_2^h$, take the blocks $\{x,y,x+y\}$ for distinct nonzero $x,y$. Color a vertex by the position of its first nonzero coordinate. If the first nonzero positions of $x$ and $y$ differ, the earlier one is also the first nonzero position of $x+y$; if they agree, the first nonzero position of $x+y$ is later. Thus each block has exactly two colors. The class sizes are $1,2,4,\ldots,2^{h-1}$ and the upper chromatic number is $h$ by (\ref{logbound}).

The central obstruction is that a bicoloring forces a large D-independent color class, whereas a typical Steiner triple system has no independent subset of linear size. The argument is noncomputational but uses the deep enumeration theorem (\ref{enum}). Whether a more elementary counting proof can establish the same conclusion is a natural question. The priority of the quantitative formulation merits further literature review before submission.
\section*{Acknowledgments}
The author thanks ChatGPT (OpenAI) for assistance with the development of the proof, organization of the survey, and preparation of the manuscript.

\end{document}